\documentclass[11pt,reqno,a4paper]{amsart}
\usepackage{lmodern,amssymb,microtype}
\usepackage[a4paper,textwidth=162mm,textheight=248mm,centering,headsep=6mm]{geometry}
\usepackage[unicode,hidelinks]{hyperref}
\hypersetup{pdftitle={Continuity of the phase transition for the random-cluster model with 1 < q < 2},
	pdfauthor={Wei Wu and Shang Jie Yang}}
\newtheorem{theorem}{Theorem}[section]
\newtheorem{lemma}[theorem]{Lemma}
\newtheorem{proposition}[theorem]{Proposition}
\theoremstyle{remark}
\newtheorem{remark}[theorem]{Remark}
\numberwithin{equation}{section}
\newcommand{\Z}{\mathbb Z}
\newcommand{\E}{\mathbb E}
\newcommand{\ind}{\mathbf 1}
\newcommand{\pc}{p_{\mathrm c}}
\newcommand{\La}{\Lambda}
\newcommand{\w}{\mathrm w}
\newcommand{\ncon}{\not\leftrightarrow}
\newcommand{\con}{\leftrightarrow}
\newcommand{\arx}[1]{\href{https://arxiv.org/abs/#1}{arXiv:#1}}
\newcommand{\step}[1]{\par\smallskip\noindent\textit{#1.}\enspace}
\newcommand{\pen}{\mathrm{pen}}
\newcommand{\miss}{\mathrm{miss}}
\newcommand{\Zpen}{Z_{\pen}}
\newcommand{\Zmiss}{Z_{\miss}}
\newcommand{\Zp}{Z_{+1}}
\newcommand{\Zm}{Z_{-1}}
\newcommand{\Zpt}{Z_{+t}}
\newcommand{\Zmt}{Z_{-t}}
\newcommand{\cl}{\mathcal C}
\newcommand{\V}{\mathcal{V}}
\newcommand{\cX}{\mathcal X}

\newcommand{\Zd}{Z(D)}
\hypersetup{
	colorlinks=true,
	linkcolor=blue,
	filecolor=magenta,
	urlcolor=blue,
	citecolor=blue,
	pdfstartview=FitH,
	breaklinks=true
}

\begin{document}
	\title[Critical random-cluster percolation for $1<q<2$]{Continuity of the phase transition for the\\ random-cluster model with $1<q<2$}
	\author{Wei Wu}
	\address{Mathematics Department,	New York University Shanghai, 567 West Yangsi Road, Pudong, Shanghai}
	\email{wei.wu@nyu.edu}
	\author{Shangjie Yang}
	\address{Department of Applied Mathematics,    Fluminense Federal University, Niterói/RJ, 24210-201, Brasil}
	\email{syang@id.uff.br}
	\begin{abstract}
		We prove that for every $d\ge 3$ and $1<q<2$, the critical wired
		random-cluster measure on the nearest-neighbour lattice $\Z^d$
		almost surely has no infinite cluster. The proof relies on a new
		separation inequality that controls the effect of conditioning
		on the presence of two distinct large clusters.
	\end{abstract}
	\maketitle
	
	\section{Introduction}
	
	Let $G=(V,E)$ be a finite graph with boundary $\partial G\subseteq V$.
	Denote by $\omega\subseteq E$ the set of open edges.
	We write $\mathcal C(\omega)$ for the collection of open clusters,
	including isolated vertices, and $C_x$ for the open cluster containing
	$x$. Write $A\leftrightarrow B$ if an open cluster meets both $A$
	and $B$.
	
	For $p\in[0,1]$ and $q\ge1$, the random-cluster measure on $G$ with
	boundary conditions $\xi\in\{0,\mathrm w\}$ is defined by
	\begin{equation}\label{eq:fk}
		\phi^\xi_{G,p,q}(\omega)
		=\frac{1}{Z^\xi_{G,p,q}}\,
		p^{|\omega|}(1-p)^{|E|-|\omega|}q^{k^\xi(\omega)},
		\qquad \omega\subseteq E,
	\end{equation}
	where $Z^\xi_{G,p,q}$ is the normalizing constant. Under free boundary
	conditions ($\xi=0$), $k^0(\omega)$ is the number of open clusters.
	Under wired boundary conditions ($\xi=\mathrm w$), $k^{\mathrm w}(\omega)$
	is the number of open clusters after identifying all vertices of
	$\partial G$. We fix $q$ throughout and suppress it from the notation.
	
	On the nearest-neighbour lattice $\Z^d$, let
	\[
	\Lambda_R=[-R,R]^d\cap\Z^d,\qquad
	\partial\Lambda_R=\{x\in\Z^d:\|x\|_\infty=R\}.
	\]
	The infinite-volume free and wired random-cluster measures are the
	respective weak limits
	\[
	\phi^0_{\Z^d,p}=\lim_{R\to\infty}\phi^0_{\Lambda_R,p},
	\qquad
	\phi^{\mathrm w}_{\Z^d,p}
	=\lim_{R\to\infty}\phi^{\mathrm w}_{\Lambda_R,p}.
	\]
	We write $\phi(A)$ for the probability of an event $A$ and $\phi[f]$
	for the expectation of a function $f$. Define
	\[
	\theta_q^{\mathrm w}(p)
	=\phi^{\mathrm w}_{\Z^d,p}(0\leftrightarrow\infty),
	\qquad
	p_{\mathrm c}=p_{\mathrm c}(q)
	=\inf\{p:\theta_q^{\mathrm w}(p)>0\}.
	\]
	We study the infinite volume percolation probability at $p_c$. 

	\begin{theorem}\label{th:main}
		For $d\ge3$ and $1<q<2$ we have $\theta_q^\w(\pc)=0$.
		In particular, $\theta_q^\w$ is continuous at $\pc$.
	\end{theorem}
	
	\step{Background and related work}
	For which values of $q\ge1$ is the phase transition continuous in every
	dimension $d\ge2$? It is conjectured for $1\le q\le2$,
	as discussed by Duminil-Copin~\cite[Remark~5.2]{DC}. To our knowledge,
	Theorem~\ref{th:main} gives the first proof of continuity for $1<q<2$
	in dimensions $d\ge3$. Together with the planar result and the known
	cases of Bernoulli percolation ($q=1$) and the Ising model ($q=2$),
	it establishes continuity for all $q\in[1,2]$ and $d\ge2$.
	
	On the square lattice, the order of the transition is known for every
	$q\ge1$. Beffara and Duminil-Copin~\cite{BD} identified the critical
	point as the self-dual point $\pc=\sqrt q/(1+\sqrt q)$.
	Duminil-Copin, Sidoravicius and Tassion~\cite{DST} proved continuity
	for $1\le q\le4$, and subsequently,  the paper ~\cite{DGHMT} proved discontinuity for $q>4$, confirming
	Baxter's prediction~\cite{Bax}.
	
	For $q>2$, one expects a discontinuous transition in sufficiently
	high dimensions. This prediction is consistent with the mean-field
	random-cluster model on the complete graph, for which~\cite{BGJ} proved that the transition is continuous
	if and only if $q\le2$.   For $q=3$,   numerical
	studies indicate a first-order transition on $\Z^3$~\cite{JV}.
	Proving discontinuity for $q=3$ and $d=3$ remains an open problem.
	
	At $q=2$, the Edwards--Sokal coupling~\cite{ES} identifies
	$\theta_2^\w(p)$ with the spontaneous magnetization of the Ising
	model. Aizenman and
	Fern\'andez~\cite{AF} proved continuity for $d\ge4$. Aizenman,
	Duminil-Copin and Sidoravicius~\cite{ADS} used the random-current
	representation to prove continuity for all
	$d\ge3$, settling the remaining case $d=3$. Mean-field behavoir at criticality in $d\le 4$ was established in \cite{Aiz82} and \cite{ADC21}.
	
	At $q=1$, the model reduces to Bernoulli percolation. On $\Z^2$,
	Harris~\cite{Har} proved that there is no infinite cluster at $p=1/2$,
	and Kesten~\cite{Kes} proved that $\pc=1/2$. In sufficiently high
	dimensions, Hara and Slade~\cite{HS} used the lace expansion to verify
	the triangle condition, which implies continuity. Fitzner and van der
	Hofstad~\cite{FH} extended this result to all $d\ge11$. Continuity
	was also established in half-spaces by Barsky, Grimmett and
	Newman~\cite{BGN} and on slabs  by
	Duminil-Copin, Sidoravicius and Tassion~\cite{DSTslab}.
	
	The cases $3\le d\le10$ remained open for decades.
	Kozma and Nitzan~\cite{KN} reduced the problem to a conjectured
	connection inequality on finite graphs. In 2026, a Lean proof produced
	by Claude under the direction of Leder~\cite{Led} established the
	required inequality and settled the continuity.  See also subsequent developments in ~\cite{BR},  ~\cite{F}  and see ~\cite{JLS} for extending the Kozma--Nitzan connection
	inequality to random-cluster measures for every $q\ge1$. 
	
	To prove continuity for
	$1<q<2$, we use an inequality that controls the effect of conditioning
	on the presence of two distinct large clusters.
	
	\step{A finite-graph separation inequality}
	Give each vertex $x$ of a finite graph $G$ a weight $\nu_x\ge0$.
	Fix $n>0$. An open cluster $K$ is \emph{large} if
	$\nu(K)=\sum_{x\in K}\nu_x\ge n$, and \emph{small} otherwise.
	For vertex sets $A_-,A_+,S$, define
	\[
	\begin{aligned}
		D(A_-,A_+)&=\{\text{there are distinct large clusters }X,Y
		\text{ with }X\cap A_-\ne\varnothing,\ Y\cap A_+\ne\varnothing\},\\
		\V_S&=\{\text{every cluster meeting }S\text{ is small}\}.
	\end{aligned}
	\]
	We abbreviate $D=D(A_-,A_+)$ and write $D_G,\V^G_S$ when specifying the graph.
	The sets may overlap. For instance, $D(A,A)$ means that at least two
	distinct large clusters meet $A$. Opening an edge can destroy $D$ by
	merging the two clusters.
	
	\begin{theorem}[Separation inequality]\label{th:mid}
		For a finite-graph random-cluster law $P$ with $1<q<2$ and arbitrary
		edge parameters in $[0,1]$,
		\begin{equation}\label{eq:mid}
			P(D\cap \V_S)\le P(D)P(\V_S)^{t^2},
			\qquad t=\frac{2-q}{500}.
		\end{equation}
	\end{theorem}
	
	To see how this inequality helps with the continuity proof,  suppose $P(\V_S)^{t^2}\le 1/5$,  on $D\setminus \V_S$
	a large cluster meeting $S$ must differ from at least one of $X,Y$.
	Consequently
	\begin{equation}\label{eq:bisect}
		\tfrac45 P(D(A_-,A_+))
		\le P(D(A_-,S))+P(D(S,A_+)).
	\end{equation}
	Taking $S$ halfway between two translates of a box reduces the distance
	to be considered by half. After comparing boundary conditions
	(Section~\ref{sec:boundary}) and bounding the probability of two large
	clusters in one box (Section~\ref{sec:local}), we iterate over a geometric scale to
	prove continuity (Section~\ref{sec:scales}).
	
	For independent bonds \eqref{eq:mid} holds with exponent $1/3$
	\cite[Lemma~2.1]{WY}. For FK percolation, conditioning one edge to be
	open can change the law of all the others. Section~\ref{sec:mid}
	proves \eqref{eq:mid} by introducing an external field at one endpoint of that edge.
	
	\section{Free and wired connections}\label{sec:boundary}
	We will use the following normalised weights for the random cluster measure.  For $p_e<1$ define the edge weight
	$w_e=p_e/(1-p_e)$. For an event $\mathcal A \in \Omega_G:=\{0,1\}^G$ and a nonnegative
	function $F$ on $\mathcal A$, define
	\begin{equation}\label{eq:partition}
		Z_G(\mathcal A;F)=\sum_{\omega\in\mathcal A}
		q^{|\cl_G(\omega)|}\Bigl(\prod_{e\in\omega}w_e\Bigr)F(\omega),
		\qquad Z_G(\mathcal A)=Z_G(\mathcal A;1),\quad Z_G=Z_G(\Omega_G).
	\end{equation}
	Denote by the free measure  $P(\mathcal A)=Z_G(\mathcal A)/Z_G$.
	Multiplying all weights by $\prod_e(1-p_e)$ gives the usual random cluster measure \eqref{eq:fk},  which extends the law continuously to $p_e=1$.
	Wiring $T\subseteq V$ means identifying the  vertices in $T$.    Let $P^T$ be the measure with wired boundary condition on $T$.   
	
	We recall the FK comparisons used below \cite{G}. For $e=xy$,
	\[
	P(e\text{ open}\mid\omega\setminus\{e\})
	=\begin{cases}
		p_e & \text{if $x$ and $y$ are already connected},\\
		p_e/[p_e+q(1-p_e)] & \text{otherwise}.
	\end{cases}
	\]
	Indeed, only in the second case does opening $e$ reduce the number
	of open clusters.
	
	We will use the standard comparison inequalities, the domain Markov
	property and the FKG inequality for the random-cluster model
	\cite{G}. In particular, for any boundary condition $\xi$,
	\[
	\phi^0_{G,p}\preceq\phi^\xi_{G,p}\preceq\phi^{\mathrm w}_{G,p},
	\]
	where $\preceq$ denotes stochastic domination. By the domain Markov
	property, the same bounds hold for the conditional law inside a box
	given the configuration outside the box. 
	
	We will also use the following consequence of FKG. Reweighting a
	random-cluster measure by a nonnegative decreasing function can only decrease the probability of an increasing
	event.
	
	As boxes increase, their free laws increase and their wired laws decrease
	on local increasing events, giving translation-invariant limits by domain
	comparison. In particular,
	$\phi^{\w}_{\La_R,p,q}(0\con\partial\La_R)\downarrow\theta_q^\w(p)$. Indeed, for $\ell<R$,
	$\theta_q^\w(p)\le \phi^{\w}_{\La_R,p,q}(0\con\partial\La_R) \le\phi^\w_{\La_R,p,q}(0\con\partial\La_\ell)$.
	Let $R\to\infty$ and then $\ell\to\infty$. A standard self-avoiding walk argument gives $\pc>0$.  
	
	\begin{lemma}\label{lem:wire}
		For any two vertex sets $S,T$,
		\begin{equation}\label{eq:wire}
			P(S\ncon T)\le P^T(S\ncon T)^{t^2}.
		\end{equation}
	\end{lemma}
	\begin{proof}
		Assume $T\ne\varnothing$. Add two vertices $a_-,a_+$, each joined to
		every vertex of $T$ by an edge of weight $w$. Give only these two new
		vertices weight one, all others weight zero, and take $n=1$. Under the
		measure $P_w$ on  the enlarged graph we have
		\[
		D(\{a_-\},\{a_+\})=\{a_-\ncon a_+\},\qquad
		\V_S=\{S\ncon\{a_-,a_+\}\}.
		\]
		Apply \eqref{eq:mid} in the form $P_w(\V_S\mid D)\le P_w(\V_S)^{t^2}$.
		
		As $w\to\infty$, all new edges open with probability tending to one,
		so $P_w(\V_S)\to P^T(S\ncon T)$. Under $D$, at most $|T|$ new edges
		can open, one per site. Only configurations attaining this maximum
		survive in the limit.
		Each old cluster meeting $T$ must send all its sites in $T$ to the same
		new vertex. It has two choices, each reducing the number of open clusters
		by one.
		Thus if $N_T$ counts the old clusters meeting $T$, the conditional limit is
		\[
		\lim_{w\to\infty}P_w(\V_S\mid D)
		=\frac{\E_P[\ind_{\{S\ncon T\}}(2/q)^{N_T}]}{\E_P[(2/q)^{N_T}]}
		\ge P(S\ncon T).
		\]
		Where the last step follows from FKG since both $\ind_{\{S\ncon T\}}$ and $(2/q)^{N_T}$ are decreasing functions. 
	\end{proof}
	
	In particular $P(S\con T)\ge t^2 P^T(S\con T)$, since
	$1-(1-x)^{t^2}\ge t^2x$. Applying this in boxes and using domain
	comparison gives $\phi^0_{\Z^d,p}(0\con\infty)\ge t^2\theta_q^\w(p)$.

	For $m<R$, a path from $\La_m$ to $\partial\La_R$ can start at its last
	visit to $\La_m$. Thus the crossing event is determined by the edges
	outside the internal edge set of $\La_m$. Given these edges, the
	probability of an arm from $0$ to $\partial\La_m$ is at most $w_m(p)$.
	It follows that
	\begin{equation}\label{eq:anncond}
		\phi^{\w}_{\La_R,p,q}(0\con\partial\La_R) \le \phi^{\w}_{\La_m,p,q}(0\con\partial\La_m)\,\phi^\w_{\La_R,p}(\La_m\con\partial\La_R).
	\end{equation}

	\section{Two large clusters in one box}\label{sec:local}
	Throughout this section $P=\phi^0_{\Z^d,p}$ with $0<p<\pc$. All clusters
	are finite almost surely, by comparison with the wired law. Give every
	vertex weight one and let $n\ge1$ be an integer. In particular
	\[
	D_n(x,y)=\{C_x\ne C_y,\ |C_x|\ge n,\ |C_y|\ge n\}.
	\]
	
	Recall that $\phi^0_{\Z^d,p}$ satisfies the domain Markov property.
	Conditional on the edge configuration outside a finite box,
	the law inside is the FK measure with boundary conditions
	induced by the exterior open connections.
	
	\begin{lemma}\label{lem:pair}
		Let $H$ be a translate of $\{0,\ldots,\ell-1\}^d$
		for some integer $\ell\ge1$. For $x,y\in H$, set $
		\rho=\phi^0_{H,p}(x\con y).$
		Then
		\[
		\phi^0_{\Z^d,p}(D_n(x,y))\le\frac{3|H|}{\rho\sqrt n}.
		\]
	\end{lemma}
	\begin{proof}
		We adapt the cluster-counting argument of Aizenman, Kesten and Newman
		\cite{AKN} and Hutchcroft \cite{H}, as in \cite[Lemma~2.3]{WY}.
		The idea is to give each cluster of size at least $n$ one unit of
		weight, shared equally among its vertices.  Merging two such
		clusters costs one unit.
		
		Tile $\Z^d$ by translates $H_i=H+\ell i$, $i\in\Z^d$, where $\ell$ is the
		number of sites along a side. For each $i\in\Z^d$, set
		\[
		x_i=x+\ell i,\qquad y_i=y+\ell i,
		\qquad D_i=D_n(x_i,y_i).
		\]
		Let $F_i$ be the event that $x_i$ and $y_i$ are connected
		by an open path contained in $H_i$.
		Given all edges except those internal to $H_i$, let $r_i$ be the
		probability of $F_i$ under the FK law with the resulting exterior
		boundary conditions. Thus $r_i\ge\rho$, and $r_i$ is increasing in the
		exterior edges. Set
		\[
		\xi_i=r_i-\ind_{F_i},\qquad
		Y_i=\sum_{K:\,K\cap H_i\ne\varnothing}\min\{|K|/n,1\},
		\]
		where $K$ runs over open clusters. Opening an internal edge cannot
		increase $Y_i$, by subadditivity. If it destroys $D_i$, it merges two
		large clusters and $Y_i$ drops by one. Thus $Y_i-\ind_{D_i}$ and $\xi_i$
		are both decreasing in the internal edges. Conditional FKG and the
		conditional mean zero of $\xi_i$ give
		\[
		\E[\xi_iY_i]\ge \E[\xi_i\ind_{D_i}]
		=\E[r_i\ind_{D_i}]\ge\rho \phi^0_{\Z^d,p}(D_i),
		\]
		where $F_i\cap D_i=\varnothing$ gives the equality.
		
		Since
		\[
		\min\{|K|/n,1\}=\frac{|K|}{\max\{n,|K|\}},
		\]
		we may distribute the weight of each cluster equally among
		its vertices. Grouping the vertices according to the tiles
		containing them gives
		\begin{align}\label{e.1}
			\E[\xi_0Y_0]
			=\sum_{j\in\Z^d}\sum_{z\in H_j}
			\E\left[
			\frac{\xi_0\ind_{\{C_z\cap H_0\ne\varnothing\}}}
			{\max\{n,|C_z|\}}
			\right]
			&=\sum_{j\in\Z^d}\sum_{z\in H_0}
			\E\left[
			\frac{\xi_{-j}\ind_{\{C_z\cap H_{-j}\ne\varnothing\}}}
			{\max\{n,|C_z|\}}
			\right]\\
			&=\sum_{z\in H}\E\left[
			\frac{\sum_{i:\,H_i\cap C_z\ne\varnothing}\xi_i}
			{\max\{n,|C_z|\}}
			\right].
		\end{align}
		The second equality follows from translation invariance
		by translating each summand by $-\ell j$. All sums are
		absolutely integrable since $|\xi_i|\le1$ and $C_z$ meets
		at most $|C_z|$ tiles.

		For a given $z$,  order the tiles meeting $C_z$ by the length of a shortest
		open path from $z$ to the tile, breaking ties by a fixed ordering.  
		Let $R_i$ be the rank of tile $i$, with $R_i=\infty$ for a tile
		that $C_z$ misses.  Let
		\[
		S_k=\sum_{i:\,R_i\le k}\xi_i .
		\]
		We claim that $\E[S_k^2]\le k$. Expanding the square gives
		\[
		\E[S_k^2]
		=\sum_i\E[\ind_{\{R_i\le k\}}\xi_i^2]
		+2\sum_{i\ne j}
		\E[\ind_{\{R_j<R_i\le k\}}\xi_j\xi_i].
		\]
		Since $|\xi_i|\le1$, the diagonal terms contribute at most
		$k$. It remains to show that each cross term is nonpositive.
		
		Let $\mathcal F_i$ be the $\sigma$-algebra generated by all
		edges except those internal to $H_i$. We first observe that
		$\{R_j<R_i\le k\}$ is $\mathcal F_i$-measurable. Indeed,
		the open-path distance from $z$ to $H_i$ is determined
		without examining any internal edge of $H_i$. If this
		distance is $a$, no open path of length at most $a$ can
		enter $H_i$ and subsequently reach another tile. Thus
		the distances to all tiles preceding or tied with $H_i$
		are determined by $\mathcal F_i$. Since ties are broken
		deterministically, the assertion follows.
		
		Conditionally on $\mathcal F_i$, the variable $\xi_i$ is
		decreasing in the internal edges of $H_i$ and satisfies
		$\E[\xi_i\mid\mathcal F_i]=0$. For $j\ne i$, the variable
		$\xi_j=r_j-\ind_{F_j}$ is increasing in these edges,
		since $F_j$ is fixed and $r_j$ is increasing by FK comparison.
		Conditional FKG therefore gives
		\[
		\E[\xi_i\xi_j\mid\mathcal F_i]
		\le \E[\xi_i\mid\mathcal F_i]
		\E[\xi_j\mid\mathcal F_i]=0.
		\]
		Consequently,
		\[
		\E[\ind_{\{R_j<R_i\le k\}}\xi_j\xi_i]
		=\E\left[\ind_{\{R_j<R_i\le k\}}
		\E[\xi_j\xi_i\mid\mathcal F_i]\right]\le0.
		\]
		This proves the claim. All interchanges of summation and
		expectation are justified since at most $k^2$ terms are
		nonzero in each configuration and each is bounded by one.
		
		Write $S_\infty$ for the sum over all tiles meeting $C_z$ and let
		$M=\max\{n,|C_z|\}$. There are at most $|C_z|$ such tiles, so
		$S_k=S_\infty$ for $k\ge M$. Using the telescoping identity
		$\sum_{k\ge M}1/[k(k+1)]=1/M$, we obtain
		\begin{align*}
			\E\left[\frac{|S_\infty|}{M}\right]
			=\E\left[\sum_{k\ge M}\frac{|S_k|}{k(k+1)}\right]
			\le\sum_{k\ge n}\frac{\E|S_k|}{k(k+1)}
			\le\sum_{k\ge n}\frac{\sqrt{k}}{k(k+1)}
			\le\frac3{\sqrt n},
		\end{align*}
		where we used Cauchy--Schwarz and $\E[S_k^2]\le k$.
		Summing over $z\in H$ in \eqref{e.1} gives
		\[
		\rho\,\phi^0_{\Z^d,p}(D_n(x,y))
		\le \E[\xi_0Y_0]\le\frac{3|H|}{\sqrt n}.
		\]
	\end{proof}
	
	For a fixed cube $B$, take $H=B$ and bound $\rho$ below by the free
	probability that every edge in $B$ is open at $p=\pc/2$. Summing over
	$x,y\in B$ gives a finite constant $C_B$ such that
	\begin{equation}\label{eq:local}
		\phi^0_{\Z^d,p}(D(B,B))\le C_B n^{-1/2}\qquad(\pc/2\le p<\pc).
	\end{equation}

	\section{Proof of continuity}\label{sec:scales}
	In this section we combine the separation inequality Theorem~\ref{th:mid} and Lemma \ref{lem:pair} to conclude Theorem \ref{th:main}.  Fix $m\ge2$ and set $K=\La_m$, $B=\La_{m+1}$.
	We assign unit weight to every vertex,
	so that a cluster is large if and only if it contains at least
	$n$ vertices. We will prove that
	for some $\eta>0$ independent of $m$,
	\begin{equation}\label{eq:contraction}
		\phi^{\w}_{\La_R,p_c,q}(0\con\partial\La_R)\le (1-\eta)\phi^{\w}_{\La_m,p_c,q}(0\con\partial\La_m)
		\qquad\text{for all } R\ge R_0(m).
	\end{equation}

	\step{Subcritical cluster sizes}
	Let $\pc/2\le p<\pc$ and $P=\phi^0_{\Z^d,p}$.  As in  \cite[Section~3]{WY},  set
	\[
	M_x=\max_{z\in K+x}|C_z|,\qquad
	\rho_j=P(M_0\ge7^j),\qquad \delta=5^{-1/t^2}.
	\]
	Since every cluster is finite, $\rho_j\downarrow0$. We show that $\rho_j$ must fall below $1-\delta/2$ by an index
	depending only on $K,d,q$, uniformly in $p$.
	
	\step{Iterating over geometric scales}
	Suppose $\rho_j\ge1-\delta$. At threshold $n=7^j$ write
	$\Delta_j(x,y)=P(D(K+x,K+y))$. Any translate $S=K+z$ satisfies
	$P(\V_S)^{t^2}\le1/5$. Taking $z$ to be a midpoint rounded to the lattice, \eqref{eq:bisect}
	gives
	\[
	\Delta_j(x,y)\le\tfrac52\max\{\Delta_j(x,z),\Delta_j(z,y)\}.
	\]
	If $\|x-y\|_\infty\le 2^j$, after $j$ iterations the distance is at
	most one. Both translates then lie in a translate of $B$. Apply \eqref{eq:local} gives
	\begin{equation}\label{eq:bisbound}
		\sup_{\|x-y\|_\infty\le2^j}\Delta_j(x,y)
		\le (5/2)^j C_B\,7^{-j/2}.
	\end{equation}
	
	\step{Second moment estimate}
	Notice that $\rho_j-\rho_{j+1}$ is the probability that $7^j\le M_0<7^{j+1}$.
	Count such clusters in a cube of size $2^j$,
	\[
	Q_j=\{0,\ldots,2^j-1\}^d,\qquad
	N_j=\sum_{x\in Q_j}\ind_{\{7^j\le M_x<7^{j+1}\}} .
	\]
	For each counted $x$ choose a large cluster $X$ meeting $K+x$.
	Fewer than $7^{j+1}|K|$ translates $K+y$ can meet $X$, since
	$y=z-k$ for some $z\in X$ and $k\in K$. Every other counted $y$
	gives a second large cluster distinct from $X$. Counting ordered pairs
	gives
	\[
	N_j^2\le 7^{j+1}|K|N_j+
	\sum_{x,y\in Q_j}\ind_{D(K+x,K+y)}.
	\]
	Now $\E N_j=|Q_j|(\rho_j-\rho_{j+1})$. Use
	$(\E N_j)^2\le\E N_j^2$, $N_j\le|Q_j|$ and \eqref{eq:bisbound} to obtain
	\begin{equation}\label{eq:count}
		(\rho_j-\rho_{j+1})^2
		\le 7|K|\left(\frac7{2^d}\right)^j+
		C_B\left(\frac5{2\sqrt7}\right)^j .
	\end{equation}
	
	Both terms decay exponentially for $d\ge 3$. Choose $j_0$
	so that the sum over $j\ge j_0$ of the square roots of the right side
	of \eqref{eq:count} is less than $\delta/2$. Let $k\ge j_0$ be the first
	index with $\rho_k<1-\delta$. Such a $k$ exists, and \eqref{eq:count}
	holds at every index from $j_0$ to $k-1$. Hence
	\[
	\rho_{j_0}=\rho_k+\sum_{j=j_0}^{k-1}(\rho_j-\rho_{j+1})<1-\delta/2 .
	\]
	
	\step{Passage to criticality}
	Take $R\ge m+7^{j_0}$. A crossing from $K$ to $\partial\La_R$
	contains at least $7^{j_0}$ vertices. By stochastic domination,
	\[
	\phi^0_{\La_R,p}(K\con\partial\La_R)\le \rho_{j_0}<1-\delta/2.
	\]
	Since $j_0$ is independent of $p$, finite-volume continuity gives the
	same inequality at $\pc$. Lemma~\ref{lem:wire} then gives
	\[
	\phi^\w_{\La_R,\pc}(K\ncon\partial\La_R)
	\ge (\delta/2)^{1/t^2}=:\eta .
	\]
	This proves \eqref{eq:contraction} by \eqref{eq:anncond}.
	Let $R\to\infty$ first and then $m\to\infty$. We obtain
	$\theta_q^\w(\pc)\le(1-\eta)\theta_q^\w(\pc)$, so
	$\theta_q^\w(\pc)=0$. Finally, $\theta_q^\w(p)=\inf_R \phi^{\w}_{\La_R,p,q}(0\con\partial\La_R)$ is
	upper semicontinuous as an infimum of continuous functions. Since it
	is nonnegative, it is continuous at $\pc$.\hfill$\square$
	
	\begin{remark}[Logarithmic bounds]\label{rem:rate}
		The iteration above can be improved and tracking the dependence on $m$ gives a quantitative continuity statement,  such that for some $C,\alpha>0$ depending
		only on $d,q$,
		\[
		\phi^{\w}_{\La_R,p_c,q}(0\con\partial\La_R) \le C(\log R)^{-\alpha},\qquad
		\theta_q^\w(\pc+s)\le C(\log(1/s))^{-\alpha}
		\quad(R\ge2,\ 0<s\ll1).
		\]
	\end{remark}
	
	\section{Proof of the Separation inequality}\label{sec:mid}
	
	We return to a finite graph $G=(V,E)$ and use the notation of
	\eqref{eq:partition}. Write $P$ for the free FK measure and $Z=Z_G$.
	Recall that $D=D(A_-,A_+)$ requires two distinct large clusters,
	and that $\V_S$ is the event that every cluster meeting $S$ is small.
	We keep the vertex weights $\nu_x$ and the threshold $n$ arbitrary.
	For now assume $p_e<1$ for all $e$.
	
	In terms of partition functions, Theorem~\ref{th:mid} asks us to prove
	\[
	Z(D\cap\V_S)\,Z^{t^2}\le \Zd\,Z(\V_S)^{t^2},
	\qquad t=\frac{2-q}{500}.
	\]
	
	The proof proceeds by coloring the clusters.  Given the edges, independently declare each open cluster active with
	probability $1/q$ and inactive otherwise.  The idea is to introduce two external fields $B$ and $H$.
	The field $B$ allows us to redistribute weight between deletion
	and contraction. When deleting an edge $sy$ with $s\in S$, we
	increase the field at $y$ by a suitable amount.
	
	After all edges incident to $s$ have been deleted, we are left
	with a modified field $B$ on the remaining graph. The role of
	the second field $H$ is to provide an estimate that controls
	the effect of these modifications. We will explain this step
	in Section~\ref{sec:free}.
	
	\subsection{Coloring the clusters and adding a ghost}\label{sec:ghost}
	
	Write $A$ for the set of
	active vertices and $\E_{\rm col}$ for expectation over the colors
	with the edges fixed. Including the FK factor $q$, the
	weights of the two possible colors of a cluster are
	\[
	q\cdot\frac1q=1,\qquad q\cdot\left(1-\frac1q\right)=q-1.
	\]
	In particular, merging two active clusters leaves their combined
	weight unchanged. This observation will be used at the edge $sy$.
	
	For a vertex field $H\ge0$ and $U\subseteq V$, write
	$H(U)=\sum_{i\in U}H_i$ and abbreviate $H(K)$ to $H_K$ for a cluster
	$K$. Use the same convention for other fields. If $X$ is the
	activation indicator of a single cluster, set
	\[
	\psi(x)=\E e^{xX}=\frac{q-1+e^x}{q},\qquad
	I(x)=\log\E e^{x(X-1/q)}=\log\psi(x)-\frac{x}{q}.
	\]
	In particular, $I(x)\ge0$ by Jensen's inequality. Independence of
	the colors gives
	\[
	Z[H]:=Z\,\E_P\big[\E_{\rm col}e^{H(A)}\big]
	=Z\Bigl(\Omega_G\,;\prod_K\psi(H_K)\Bigr).
	\]
	
	\step{A second description of the field}
	Add a ghost vertex $g$ and give each edge $ig$ weight $e^{H_i}-1$.
	Denote the resulting FK law by $P_H$ and its expectation by $\E_H$.
	Given the original edges, a cluster $K$ contributes $q$ if it stays
	separate from $g$. If it joins $g$, summing over nonempty choices of
	its ghost edges gives $e^{H_K}-1$. The sum of these two contributions
	is $q-1+e^{H_K}=q\psi(H_K)$. The single cluster containing $g$ contributes
	a further factor $q$. Thus the enlarged partition function is $qZ[H]$.
	Throughout the proof we divide sums on the enlarged graph by this
	extra factor $q$.
	
	For the color interpretation of $Z[H]$, force the ghost cluster
	to be active. Fix the original edges and their coloring, and let
	$A$ consist of the active original vertices. Every
	ghost edge incident to an inactive vertex must be closed.
	On the other hand, any subset of the ghost edges incident to
	active vertices may be open. Merging active clusters with the
	ghost cluster leaves their color weight unchanged, since each
	active cluster has weight one. Summing over all compatible
	ghost-edge configurations therefore multiplies the original
	joint weight by
	\[
	\sum_{F\subseteq A}\prod_{i\in F}(e^{H_i}-1)
	=\prod_{i\in A}\bigl(1+(e^{H_i}-1)\bigr)
	=e^{H(A)}.
	\]
	Thus the joint law of the original edges and colors is their
	ordinary joint law reweighted by $e^{H(A)}$.
	
	\step{The centered generating function}
	Since the original clusters partition $V$, we have $\sum_K H_K=H(V)$.
	Define
	\[
	\Phi_G(H)=\log\frac{Z[H]}{Z}-\frac{H(V)}q
	=\log\E_P\exp\left\{\sum_K I(H_K)\right\}.
	\]
	Differentiating $\log Z[H]$ gives the probability that $i$ is active
	under the reweighted law. This probability is one if $i$ is connected
	to $g$ and $1/q$ otherwise. Hence, writing $m_i(H)=P_H(i\con g)$,
	\begin{equation}\label{eq:der}
		\partial_{H_i}\Phi_G(H)
		=m_i(H)+\frac{1-m_i(H)}q-\frac1q=\frac{q-1}{q}\,m_i(H).
	\end{equation}
	If $J$ is an induced subgraph of $G$, FK comparison bounds each ghost
	connection probability in $J$ by its counterpart in $G$. Integrating
	\eqref{eq:der} along $zH$, $0\le z\le1$, gives
	$\Phi_J(H)\le\Phi_G(H)$, with $H$ restricted to $J$ on the left.
	
	\subsection{The six partition functions}\label{sec:six}
	
	The first two sums record the event that $S$ misses all large
	clusters. Write $U=\bigcup_{i\in S}C_i$, where $C_i$, $D$ and $\V_S$
	always refer to the original edges. Set
	\begin{align}
		\Zpen  &=Z\bigl(D\cap\V_S\,;e^{-(t+5t^2)H(U)/10}\bigr), \label{eq:pen}\\
		\Zmiss &=Z[H]\,P_H(\V_S,\,S\ncon g).          \label{eq:miss}
	\end{align}
	In the first sum every vertex reached from $S$ is counted once.
	In the second, every cluster meeting $S$ must also miss the ghost.
	
	For the other four sums take a field $B\ge0$. We may distinguish a vertex
	$s\in S$, called the root. Set
	\[
	J_s=q\ind_{\{s\in A\}}
	\]
	in the rooted case and $J_s=1$ in the unrooted case.
	
	Given the edge configuration, let $U_g$ be the set of original
	vertices connected to $g$, and let $L$ be the union of all
	large clusters in the original graph. On $D$, let $\cX$ be
	the collection of clusters occurring in at least one pair
	defining $D$.  Define the following conditional color averages:
	\begin{align*}
		F_{+1}
		&=\E_{\rm col}\bigl[J_s e^{B(A)}
		\mid U_g\subseteq A\bigr]
		&&\text{(force the ghost cluster active)},\\
		F_{-1}
		&=\E_{\rm col}\bigl[J_s e^{-B(A)}
		\mid U_g\cap A=\varnothing\bigr]
		&&\text{(force the ghost cluster inactive)},\\
		F_{+t}
		&=\max_{X\in\cX}
		\E_{\rm col}\bigl[J_s e^{tB(A)}
		\mid X\cap A=\varnothing\bigr]
		&&\text{(force one cluster in $\cX$ inactive)},\\
		F_{-t}
		&=\E_{\rm col}\bigl[J_s e^{-tB(A)}
		\mid L\cap A=\varnothing\bigr]
		&&\text{(force all large clusters inactive)}.
	\end{align*}
	The first two averages use the clusters of the enlarged graph,
	and the last two use the original clusters and are defined
	on $D$.  
	In each conditional expectation, the specified clusters are
	forced to be active or inactive according to the conditioning
	event. Each remaining cluster is independently declared active
	with probability $1/q$ and inactive with probability $1-1/q$.  Define
	\begin{align}
		\Zp  &= Z[H]\,\E_H[F_{+1}],\label{eq:plus}\\
		\Zm  &= Z[H]\,\E_H[F_{-1}],\label{eq:minus}\\
		\Zpt &= Z(D\,;F_{+t}),\label{eq:one}\\
		\Zmt &= Z(D\,;F_{-t}).\label{eq:all}
	\end{align}
	
	\begin{proposition}\label{prop:master}
		For all nonnegative vertex fields $H$ and $B$, the inequality
		\begin{equation}\label{eq:master}
			\Zpen\,\Zp^{(t+5t^2)/10}
			\le \Zpt^{3/5}\,\Zmt^{2/5}\,
			\Zm^{(t-5t^2)/10}\,\Zmiss^{t^2}
		\end{equation}
		holds both in the unrooted case and for every choice of root
		$s\in S$.
	\end{proposition}
	
	\begin{proof}[Proof of Theorem~\ref{th:mid} assuming Proposition~\ref{prop:master}]
		Take $H=B=0$ in the unrooted inequality. All four color averages
		are one, so $\Zp=\Zm=Z$, $\Zpt=\Zmt=\Zd$, $\Zpen=Z(D\cap\V_S)$
		and $\Zmiss=Z(\V_S)$. Cancelling powers of $Z$ in \eqref{eq:master}
		gives \eqref{eq:mid}. Continuity in the edge parameters covers
		the case where some $p_e=1$.
	\end{proof}

	\subsection{The induction}\label{sec:induction}
	
	We prove both forms of \eqref{eq:master} by induction on $|V|+|E|$.
	The only two reductions we need are proved in
	Sections~\ref{sec:edge} and~\ref{sec:free}.
	
	\begin{lemma}[Graph reduction]\label{lem:root-edge}
		Let $e=sy$ have positive weight, with $s$ the root and $y\ne s$.
		If the rooted inequality holds for all data on $G\setminus e$
		and $G/e$, it holds on $G$ with root $s$.
	\end{lemma}
	
	\begin{lemma}[Removing the root]\label{lem:remove-root}
		Fix $G$, the vertex weights, $n$ and $A_-,A_+$.
		If the rooted inequality holds at $B=0$ for all $H\ge0$ and all
		$s\in S\subseteq V$, then the unrooted inequality holds for every
		$S\subseteq V$ and all $H,B\ge0$.
	\end{lemma}
	
	\begin{proof}[Proof of Proposition~\ref{prop:master}]
		With at most one vertex, $D$ is empty. Assume both assertions on
		smaller graphs. We may discard edges of weight zero and self-loops,
		since a self-loop multiplies all six sums by the same factor and
		\eqref{eq:master} is homogeneous.
		
		Fix $s\in S$. If an edge $e$ meets $s$, both $G\setminus e$ and
		$G/e$ are smaller, so Lemma~\ref{lem:root-edge} applies.
		
		Suppose $s$ is isolated. We may assume $\Zpen>0$, so $\{s\}$ is small. The fields at $s$ cancel from \eqref{eq:master}. Indeed,
		the edge $sg$ must be closed in $\Zmiss$ and $\Zm$, while in
		$\Zp$ summing over its two states supplies the factor $e^{H_s}$ by
		Section~\ref{sec:ghost}. This cancels the factor in $\Zpen$.
		Also $J_s$ forces $s$ to be active, so each $Z_\sigma$ acquires
		the factor $e^{\sigma B_s}$. The coefficients of $B_s$ agree since
		$(3/5-2/5)t-(t-5t^2)/10=(t+5t^2)/10$. 
		We can thus set $H_s=B_s=0$. Deleting $s$ from $G$ and from $A_-,A_+$ and $S$ leaves
		the events $D$ and $\V_S$ unchanged, and removes a factor $q$ from each of
		the six sums. The \emph{unrooted}
		inequality on $G-\{s\}$ gives the result.
		
		This proves the rooted inequality for every $s\in S$ and all fields.
		Lemma~\ref{lem:remove-root} gives the unrooted inequality on the
		same graph, completing the induction.
	\end{proof}
	
	\subsection{Deletion and contraction at the root}\label{sec:edge}
	
	\begin{proof}[Proof of Lemma~\ref{lem:root-edge}]
		Write $w=w_e$, $G_0=G\setminus e$ and $G_1=G/e$. On contraction
		keep the merged vertex as root, take the images of $S,  A_-,  A_+$
		and add the endpoint values of $\nu,H,B$. For $\sigma\in\{\pen,\miss,+1,-1,+t,-t\}$, splitting according to
		the state of $e$ gives
		\begin{equation}\label{eq:split}
			Z_\sigma=Z_{\sigma,0}+wZ_{\sigma,1},
		\end{equation}
		where $Z_{\sigma,j}$ is the corresponding sum on $G_j$. This also holds with
		ghost edges, since the two parallel edges to $g$ on contraction have
		combined weight $e^{H_s+H_y}-1$.
		
		Raise the two sides of \eqref{eq:master} to the power $10/(10+t+5t^2)$
		and denote the resulting weighted geometric means by $\mathcal L$
		and $\mathcal R$. To obtain equality in H\"older's inequality on
		the left, we split $\Zpen$ and $\Zp$ in the same proportions.
		
		\step{Choosing the field shift}\label{sec:match}
		Assume $\Zpen>0$. The fractions arising from $e$ open satisfy
		\[
		\frac{wZ_{\pen,1}}{\Zpen}\le P(e\text{ open})
		\le\frac{wZ_{+1,1}}{\Zp}.
		\]
		For the first bound, under the normalized weights of $\Zpen$ reveal the
		vertex sets of all large clusters. They determine $D$ and avoid $S$.
		If they contain
		$y$, then $e$ is closed. Otherwise the remaining graph has free FK
		law reweighted by
		\[
		\ind_{\{\text{all remaining clusters are small}\}}
		e^{-(t+5t^2)H(U)/10}.
		\]
		This factor is decreasing, so the bound follows by FKG and domain
		comparison. For the second bound, Section~\ref{sec:ghost} and $J_s$
		show that $\Zp$ reweights the free law by
		\[
		e^{H_{C_s}+B_{C_s}}\prod_{K\ne C_s}\psi(H_K+B_K).
		\]
		This factor is increasing under mergers since
		$\psi(x)\psi(y)\le\psi(x+y)$ and $\psi(y)\le e^y$ for $x,y\ge0$.
		Apply FKG again.
		
		On the deletion graph $G_0=G\setminus e$, increase $B_y$
		by $x$ and denote the resulting partition function by
		$Z_{\sigma,0}(x)$.  We leave the fields on
		the contraction graph $G_1$ unchanged.  For $0\le x\le\log(1+w)$ put $w_\sigma=1+w-e^{\sigma x}\ge0$.
		As $x$ runs through this interval, $w_{+1}$ decreases continuously
		from $w$ to zero.
		We can therefore choose $x$ so that
		\[
		\frac{w_{+1}Z_{+1,1}}{\Zp}=\frac{wZ_{\pen,1}}{\Zpen}.
		\]
		
		\step{The change in the color averages}
		The sums $\Zpen,\Zmiss$ are unchanged by the field shift. For the
		other four sums we claim
		\begin{equation}\label{eq:shift}
			Z_{\sigma,0}(x)+w_\sigma Z_{\sigma,1}\le Z_\sigma,
			\qquad\text{with equality for }\sigma=\pm1.
		\end{equation}
		By \eqref{eq:split} it suffices to prove
		\[
		Z_{\sigma,0}(x)-Z_{\sigma,0}(0)
		\le (e^{\sigma x}-1)Z_{\sigma,1},
		\]
		with equality for $\sigma=\pm1$.
		Fix the states of all other edges, including the ghost edges
		when present. For any fixed choice of prescribed colors,
		increasing $B_y$ by $x$ replaces
		\[
		J_s e^{\sigma B(A)}
		\quad\text{by}\quad
		J_s e^{\sigma B(A)}e^{\sigma x\ind_{\{y\in A\}}}.
		\]
		Thus the change in the sum is $e^{\sigma x}-1$ times the
		original total weight of colorings in which $y$ is active.
		
		Since $J_s$ requires $s$ to be active, both endpoints of $e$
		are active in these colorings. Contracting $e$ therefore merges
		two active clusters, each of weight one, into a single active
		cluster of weight one. The exponential factor is also unchanged
		since the fields at the two endpoints are added on contraction.
		If the endpoints are already connected, no merger is needed.
		Conversely, if deleting $e$ splits the root cluster into two
		clusters, we declare both active.
		
		For $\sigma=\pm1$ this is a bijection with the contributing colorings
		on contraction. The prescribed ghost color is respected in both
		directions. Thus the change is exactly
		$(e^{\sigma x}-1)Z_{\sigma,1}$ after summation.
		
		For $\sigma=+t$ the change is zero if $D$ fails on deletion.
		Otherwise choose $X$ maximizing the average \emph{after} the shift. The increase of the maximum is
		at most the increase for this choice. With both endpoints active,
		$X$ is disjoint from them and remains eligible on contraction,
		since its partner stays large and distinct from $X$. This bounds
		the increase by $(e^{tx}-1)Z_{+t,1}$ after summation.
		
		For $\sigma=-t$ we need the reverse comparison of weights since
		$e^{-tx}-1\le0$. Every contributing coloring on contraction has
		a small root cluster. Its pieces on deletion are still small, so
		all large clusters are unchanged. We obtain an injection into the
		deletion colorings with $y$ active. This proves \eqref{eq:shift}.
		
		\step{Combining the two graphs}
		For each $\sigma\in\{+1,-1,+t,-t\}$, take
		$Z_{\sigma,0}(x)$ and $w_\sigma Z_{\sigma,1}$ as the
		deletion and contraction terms, respectively.
		Since $\Zpen$ and $\Zmiss$ do not depend on $B$, we retain
		their original decompositions
		\begin{align*}
			\Zpen  &= Z_{\pen,0}+wZ_{\pen,1},\\
			\Zmiss &= Z_{\miss,0}+wZ_{\miss,1}.
		\end{align*}
		For the deletion terms, define
		\begin{align*}
			\mathcal L_0
			&=\Bigl[
			Z_{\pen,0}\,
			Z_{+1,0}(x)^{(t+5t^2)/10}
			\Bigr]^{10/(10+t+5t^2)},\\
			\mathcal R_0
			&=\Bigl[
			Z_{+t,0}(x)^{3/5}
			Z_{-t,0}(x)^{2/5}
			Z_{-1,0}(x)^{(t-5t^2)/10}
			Z_{\miss,0}^{t^2}
			\Bigr]^{10/(10+t+5t^2)}.
		\end{align*}
		For the contraction terms, define
		\begin{align*}
			\mathcal L_1
			&=\Bigl[
			wZ_{\pen,1}\,
			(w_{+1}Z_{+1,1})^{(t+5t^2)/10}
			\Bigr]^{10/(10+t+5t^2)},\\
			\mathcal R_1
			&=\Bigl[
			(w_{+t}Z_{+t,1})^{3/5}
			(w_{-t}Z_{-t,1})^{2/5}
			(w_{-1}Z_{-1,1})^{(t-5t^2)/10}
			(wZ_{\miss,1})^{t^2}
			\Bigr]^{10/(10+t+5t^2)}.
		\end{align*}
		The choice of $x$ gives the equality on the left below.
		The inequality on the right follows from \eqref{eq:shift} and
		H\"older's inequality.
		\[
		\mathcal L=\mathcal L_0+\mathcal L_1,\qquad
		\mathcal R\ge\mathcal R_0+\mathcal R_1.
		\]
		On $G_0$ the hypothesis with
		the shifted field gives $\mathcal L_0\le\mathcal R_0$. On $G_1$
		the hypothesis gives $\mathcal L_1\le\mathcal R_1$ provided
		\begin{equation}\label{eq:scalar}
			w\,w_{+1}^{(t+5t^2)/10}
			\le w_{+t}^{3/5} w_{-t}^{2/5} w_{-1}^{(t-5t^2)/10} w^{t^2}.
		\end{equation}
		
		If $w_{+1}=0$ this is immediate. Otherwise, with
		$f(z)=\log[w/(1+w-e^z)]$, taking logarithms reduces it to
		\[
		\frac35 f(tx)+\frac25 f(-tx)+\frac{t-5t^2}{10}f(-x)
		\le\frac{t+5t^2}{10}f(x).
		\]
		Both sides vanish at zero and have the same derivative there. The second
		derivative on the left is bounded by the one on the right, since
		$f''(z)=(1+w)e^z/(1+w-e^z)^2$ is increasing for $z<\log(1+w)$.
		Integrating twice finishes the proof.
	\end{proof}
	
	\subsection{Removing the root}\label{sec:free}
	
	\begin{proof}[Proof of Lemma~\ref{lem:remove-root}]
		The graph stays fixed throughout the proof. The rooted inequality at
		$B=0$ gives both the starting bound and a way of estimating the
		effect of the field at each vertex.
		
		\step{Two consequences of the rooted inequality}
		Assume $\Zd>0$ and put $\mu=P(\,\cdot\mid D)$.
		For $S\ne\varnothing$ fix $s\in S$ and put $m=m_s(H)$.  At $B=0$, averaging $J_s$ over the colors gives
		\[
		\Zp=(1+(q-1)m)Z[H],\quad \Zm=(1-m)Z[H],\quad
		\Zpt=\Zd,\quad \Zmt\le\Zd,
		\]
		since in $\Zpt$ we can always choose $X$ avoiding $s$. Thus
		\[
		\frac{\Zpen}{\Zd}\le
		\left(\frac{1-m}{1+(q-1)m}\right)^{(t-5t^2)/10}
		\left(\frac{\Zmiss}{(1+(q-1)m)Z[H]}\right)^{t^2}.
		\]
		Dropping the first factor and using $1+(q-1)m\ge1$ gives the
		unrooted inequality at $B=0$,
		\begin{equation}\label{eq:base}
			\Zpen\le\Zd\left(\frac{\Zmiss}{Z[H]}\right)^{t^2}.
		\end{equation}
		For $S=\varnothing$ this is an identity.
		
		For each $i\in V$, apply the same rooted bound with $S=\{i\}$,
		$s=i$ and an arbitrary field $T\ge0$ in place of $H$. The law
		$\mu$ is unchanged. Since $\Zmiss$ requires $i\ncon g$, we have
		$\Zmiss\le(1-m)Z[T]$ with $m=m_i(T)$. Hence
		\[
		\E_\mu\!\left[\ind_{\{i\notin L\}}e^{-(t+5t^2)T(C_i)/10}\right]
		\le \left(\frac{1-m}{1+(q-1)m}\right)^{(t+5t^2)/10}
		\le 1-\frac{q(t+5t^2)}{10}m.
		\]
		The last bound is the tangent at zero. Indeed, the second derivative
		of the power has the sign of $q(t+5t^2)/10-(2-q)-2(q-1)m$,
		which is negative since $2-q=500t$. Subtracting from one gives
		\begin{equation}\label{eq:singleton}
			\frac{q(t+5t^2)}{10}m_i(T)
			\le \E_\mu\!\left[1-\ind_{\{i\notin L\}}e^{-(t+5t^2)T(C_i)/10}\right].
		\end{equation}
		
		\step{Increasing the field}
		Return to the original $S$ and remove the root. Only $\Zp,\Zm,\Zpt$
		and $\Zmt$ depend on $B$. Dividing by their values at $B=0$ gives
		\[
		\frac{\Zp}{Z[H]}=\E_H F_{+1},\quad
		\frac{\Zm}{Z[H]}=\E_H F_{-1},\quad
		\frac{\Zpt}{\Zd}=\E_\mu F_{+t},\quad
		\frac{\Zmt}{\Zd}=\E_\mu F_{-t}.
		\]
		Set $Y_\sigma=e^{-\sigma B(V)/q}F_\sigma$. The centering terms
		cancel in \eqref{eq:master} because
		$(t+5t^2)/10+(t-5t^2)/10=(3/5-2/5)t$. Thus, by \eqref{eq:base},
		it suffices to prove
		\begin{equation}\label{eq:goal}
			\underbrace{\frac{t+5t^2}{10}\log\E_H Y_{+1}
				-\frac{t-5t^2}{10}\log\E_H Y_{-1}}_{\displaystyle\mathcal U}
			\le\frac35\log\E_\mu Y_{+t}+\frac25\log\E_\mu Y_{-t}.
		\end{equation}
		
		We will bound the left-hand side of \eqref{eq:goal} from above and
		the right-hand side from below by $(t/h)^2\Phi_G(hB)$. For the first
		bound we use the cluster representation of $\Phi_G$. For the second
		we use its derivative \eqref{eq:der} and the singleton estimate
		\eqref{eq:singleton}.
		
		\step{Comparing the two ghost colors}\label{sec:free-field}
		For $x>0$ put $d_x=q/(e^x-1)$. Direct differentiation gives
		\begin{equation}\label{eq:Ider}
			-I'(-x)=\frac{q-1}{q(d_x+q-1)}
			\ge I'(x)=\frac{q-1}{q(d_x+1)}
			\ge\frac{q-1}{q^2}(1-e^{-x}).
		\end{equation}
		To compare the two terms in $\mathcal U$, write $1+5t=(1-5t)+10t$.
		Choose $h$ so that $1$ is the weighted mean of $q-1$ and $h$
		with weights $1-5t$ and $10t$, respectively,
		\[
		(1-5t)(q-1)+10t\,h=1+5t,
		\qquad\text{that is,}\qquad h=50+\frac q2.
		\]
		Applying Jensen's inequality to $u\mapsto 1/(d_x+u)$ gives
		\[
		(1+5t)I'(x)
		\le -(1-5t)I'(-x)+\frac{q-1}{q}\frac{10t}{d_x+h}
		\le -(1-5t)I'(-x)+\frac{10t}{h}I'(hx),
		\]
		where the second inequality follows from $d_{hx}\le d_x/h$,
		since $e^{hx}-1\ge h(e^x-1)$. Integrating from $0$ to $x$ yields
		\begin{equation}\label{eq:singlecluster}
			(1+5t)I(x)\le(1-5t)I(-x)+\frac{10t}{h^2}I(hx).
		\end{equation}
		
		Fix the enlarged edge configuration. Each cluster $K$ disjoint from
		the ghost contributes $I(\pm B_K)$ to $\log Y_{\pm1}$. The ghost
		cluster contributes $(q-1)B(U_g)/q$ to $\log Y_{+1}$ and $B(U_g)/q$
		to $\log Y_{-1}$. Its contribution to
		$(1+5t)\log Y_{+1}-(1-5t)\log Y_{-1}$ is nonpositive since
		$(1-5t)-(1+5t)(q-1)=(500-5q)t>0$.
		Applying \eqref{eq:singlecluster} to the remaining clusters gives
		\[
		Y_{+1}^{1+5t}\le Y_{-1}^{1-5t}W^{10t/h^2},
		\qquad W=\exp\left\{\sum_{K:\,g\notin K}I(hB_K)\right\}.
		\]
		Raise both sides to the power $1/(1+5t)$ and apply H\"older's
		inequality. Since $1-5t+10t/h^2\le1+5t$, we get
		\[
		(\E_H Y_{+1})^{1+5t}
		\le(\E_H Y_{-1})^{1-5t}(\E_H W)^{10t/h^2}.
		\]
		Given $U_g$, the edges in the subgraph $J$ induced by $V\setminus U_g$
		have the free FK law. Thus, by Section~\ref{sec:ghost},
		$\E_H[W\mid U_g]=e^{\Phi_J(hB)}\le e^{\Phi_G(hB)}$.
		Taking logarithms and multiplying by $t/10$ yields
		\[
		\mathcal U\le\left(\frac th\right)^2\log\E_H W
		\le\left(\frac th\right)^2\Phi_G(hB).
		\]
		
		\step{A lower bound under the conditional law}\label{sec:lower}
		Fix a configuration in $D$. From any pair of large clusters
		witnessing $D$, choose the one with smaller $B$-mass and call it
		$X$. Then $X\in\cX$ and $B_X\le B(L)/2$. Forcing $X$ inactive
		gives a lower bound on the maximum defining $F_{+t}$. Integrating
		\eqref{eq:Ider} gives $I(-x)\ge I(x)\ge0$ for $x\ge0$. Thus
		\begin{align*}
			\log Y_{+t}
			&\ge -\frac{tB_X}{q}+\sum_{K\ne X} I(tB_K)
			\ge -\frac{tB(L)}{2q}+\sum_{K\text{ small}}I(tB_K),\\
			\log Y_{-t}
			&=\frac{tB(L)}q+\sum_{K\text{ small}}I(-tB_K)
			\ge \frac{tB(L)}q+\sum_{K\text{ small}}I(tB_K).
		\end{align*}
		Each cluster forced inactive contributes only its centering
		factor. Taking the weighted sum gives
		\[
		\frac35\log Y_{+t}+\frac25\log Y_{-t}
		\ge\frac{tB(L)}{10q}+\sum_{K\text{ small}} I(tB_K).
		\]
		
		\step{Comparing the bounds}
		Since $\log\E_\mu Y_{\pm t}\ge\E_\mu\log Y_{\pm t}$ by Jensen's
		inequality, it remains to prove
		\begin{equation}\label{eq:take}
			\left(\frac th\right)^2\Phi_G(hB)
			\le \E_\mu\left[\frac{tB(L)}{10q}
			+\sum_{K\text{ small}} I(tB_K)\right].
		\end{equation}
		Both sides vanish at $B=0$. We compare their partial derivatives
		at each vertex $i$. By \eqref{eq:der},
		\[
		\partial_{B_i}\left[\left(\frac th\right)^2\Phi_G(hB)\right]
		=\frac{(q-1)t}{q^2}\,\frac{qt}{h}m_i(hB).
		\]
		Put $c=h(1+5t)/10\ge5$ and $x_i=tB(C_i)$. Applying
		\eqref{eq:singleton} with $T=hB$ and dividing by $c$ gives
		\[
		\frac{qt}{h}m_i(hB)
		\le\E_\mu\left[
		\frac{\ind_{\{i\in L\}}}{c}
		+\ind_{\{i\notin L\}}\frac{1-e^{-cx_i}}{c}\right].
		\]
		For $i\in L$ use $(q-1)/(cq^2)\le1/(10q)$ since $q\le2$.
		For $i\notin L$ use $(1-e^{-cx_i})/c\le1-e^{-x_i}$ and
		\eqref{eq:Ider}. The derivative is therefore at most
		\[
		\E_\mu\left[\frac{t}{10q}\ind_{\{i\in L\}}
		+tI'(x_i)\ind_{\{i\notin L\}}\right],
		\]
		which is the derivative of the right-hand side of \eqref{eq:take},
		since $\mu$ does not depend on $B$. Integrating along the segment
		from $0$ to $B$ proves \eqref{eq:take} and hence \eqref{eq:goal}.
	\end{proof}
	
	\paragraph*{Acknowledgments.}
	The work of W.W. is supported in part by a MOST grant and by the NYUSH-Boost Fund.  S.Y. is supported by CNPq Universal
	Grant 401314/2025-1, CNPq grant 408590/2024-6 and FAPESP grant 2025/27064-6. 
	
	\subsection*{Statement of AI usage}
	We benefited from the assistance of AI tools in our study. We di-
	rected ChatGPT-6.3 Astra to find a proof of the separation inequality under our direction,  and to write an initial draft of its proof.  The authors subsequently heavily revised and rewrote
	the draft.

\end{document}